\documentclass[11pt,a4paper]{article}

\usepackage[T1]{fontenc}
\usepackage{amsmath,amssymb,amsthm}
\usepackage[margin=30mm]{geometry}
\usepackage[hidelinks]{hyperref}

\newtheorem{theorem}{Theorem}[section]
\newtheorem{lemma}[theorem]{Lemma}
\newtheorem{remark}[theorem]{Remark}
\newtheorem{proposition}[theorem]{Proposition}
\newtheorem{corollary}[theorem]{Corollary}
\newtheorem{result}[theorem]{Result}
\theoremstyle{definition}
\newtheorem{definition}[theorem]{Definition}

\newcommand{\Fp}{\mathbb F_p}
\newcommand{\PG}{\operatorname{PG}}
\newcommand{\supp}{\operatorname{supp}}
\newcommand{\wt}{\operatorname{wt}}
\newcommand{\cA}{\mathcal A}
\newcommand{\cP}{\mathcal P}
\newcommand{\cT}{\mathcal T}
\newcommand{\bx}{\boldsymbol{x}}
\newcommand{\bff}{\boldsymbol{f}}
\newcommand{\bu}{\boldsymbol{u}}

\makeatletter
\renewcommand*{\@fnsymbol}[1]{\@arabic{#1}}
\newcommand{\silentthanks}[1]{\stepcounter{footnote}\protected@xdef\@thanks{\@thanks\protect\footnotetext[\the\c@footnote]{#1}}}
\makeatother

\title{Codewords with prescribed line covers in \(\mathrm{PG}(2,p)\)}

\author{%
  Sam Adriaensen\textsuperscript{1}%
  \silentthanks{%
    Department of Mathematics and Data Science,
    Vrije Universiteit Brussel, Pleinlaan 2,
    1050 Elsene, Belgium.
    Email: \href{mailto:sam.adriaensen@vub.be}
    {\texttt{sam.adriaensen@vub.be}}.
  }%
  \and
  Tam\'as Sz\H onyi\textsuperscript{2,3,4}%
  \silentthanks{%
    HUN-REN, Alfr\'ed R\'enyi Institute of Mathematics,
    Re\'altanoda utca 13--15, 1053 Budapest, Hungary.
  }%
  \silentthanks{%
    HUN-REN--ELTE Geometric and Algebraic Combinatorics
    Research Group, P\'azm\'any P\'eter s\'et\'any 1/C,
    H-1117 Budapest, Hungary.
    Email: \href{mailto:tamas.szonyi@ttk.elte.hu}
    {\texttt{tamas.szonyi@ttk.elte.hu}}.
  }%
  \silentthanks{%
    University of Primorska FAMNIT,
    Glagolja\v ska ulica 8, 6000 Koper, Slovenia.
  }%
  \and
  Zsuzsa Weiner\textsuperscript{3,5}%
  \silentthanks{%
    Prezi.com, Budapest, Hungary.
    Email: \href{mailto:zsuzsa.weiner@gmail.com}
    {\texttt{zsuzsa.weiner@gmail.com}}.
  }%
}

\date{}

\begin{document}
\maketitle

\begin{abstract}
Let $p$ be prime, and let $C(2,p)$ be the $\Fp$-code generated by the lines of $\PG(2,p)$.
We prove that every codeword supported on a prescribed union of $k$ distinct lines is a linear combination of these lines and odd codewords supported on concurrent subfamilies of the same lines, with no restriction on $k$.
By an earlier result of Sz\H onyi and Weiner, this applies with $k=\lceil\wt(c)/(p+1)\rceil$ whenever $p>17$ and $\wt(c)<\sqrt{p/2}(p+1)$.
For a fixed covering family with $k\le p+1$ and fixed local coordinates, the decomposition is unique in a
prescribed polynomial form. The proof uses polynomial techniques.
\end{abstract}

\section{Introduction}

Let $p$ be prime. The code $C(2,p)$ is the $\Fp$-linear span
of the characteristic vectors of the lines of $\PG(2,p)$.
The support of a codeword consists of its nonzero coordinates,
and its weight is the size of its support.
The minimum weight is $p+1$, attained precisely by the
nonzero scalar multiples of line vectors; see
\cite{delsartegoethalsmacwilliams}.
A natural question is how far codewords of small weight can
be described as linear combinations of a small number of lines.

Chouinard \cite{Cho98} proved that there are no codewords
with weight in $[p+2,2p-1]$.
Fack, Fancsali, Storme, Van de Voorde and Winne
\cite[Theorem 4]{FFSVW08} classified all codewords of weight at most $2p+(p-1)/2$, for $p\ge11$.
Every nonzero codeword in this range is a linear combination
of at most two lines, with weight $p+1$, $2p$ or $2p+1$.

Bagchi \cite{Bag12} constructed a different type of codeword,
also obtained independently by De Boeck and Vandendriessche
\cite[Example 10.3.4]{DB14}.
For $p\ge5$, this codeword has weight $3p-3$ and is supported
on three concurrent lines. Its restriction to each of these
lines outside their common point is nonconstant, so it
cannot be a linear combination of the three covering lines.
This construction is the three-line odd codeword.

For $p>17$, the last two authors \cite[Theorem 4.8]{SW}
classified the codewords up to weight $3p+1$.
Besides combinations of at most three lines, the only words
are obtained from the three-line odd codeword by projectivities,
nonzero scalar multiplication, and the addition of line terms
on its three defining lines.
Their result on gaps in the weight spectrum
\cite[Corollaries 4.9 and 4.10]{SW} gives the same description
up to weight $4p-22$.

In \cite[Theorem 4.2 and Corollary 4.9]{ASW} the present authors generalised Bagchi's
construction to any prescribed family of
$m$ concurrent lines, for every $3\le m\le p+1$.
The resulting odd codewords are described by
polynomials, and are nonconstant on each defining line outside the common point.
Using these constructions, \cite{ASW} extended the
classification to weight at most $5p-36$ for $p\ge53$,
and to weight at most $4p+3$ for $37\le p\le47$.
The concluding questions in \cite[Section 7]{ASW} ask how
far a description by lines and odd codewords
continues to hold when several concurrent subfamilies occur.

We prove a decomposition theorem for an arbitrary prescribed
family of covering lines.
Every codeword supported on their union is a sum of scalar
multiples of the covering lines and odd codewords
on concurrent subfamilies of those same lines (see Theorem \ref{thm:decomposition}).
There is no restriction on the number of covering lines.
In particular, if no three covering lines are concurrent,
every codeword supported on their union is a linear
combination of the covering lines.

For small weight codewords, an earlier result of the last
two authors \cite[Theorem 4.2]{SW} shows that their supports
can be covered by few lines.
For $p>17$, every nonzero codeword $c$ satisfying
$\wt(c)<\sqrt{p/2}\,(p+1)$
has its support covered by
$N=\left\lceil{\wt(c)}/(p+1)\right\rceil$
lines.
Our decomposition theorem therefore describes all codewords
in this range using line terms and odd codewords
whose defining lines together comprise at most $N$ distinct
lines, see Subsection \ref{sec:small weights}.

\subsection{Notation and main result}

Throughout, $p$ is prime and $\cP$ denotes the point set of $\PG(2,p)$.
We identify a vector indexed by $\cP$ with the function
$c\colon\cP\longrightarrow\Fp$ whose value at each point
is the corresponding coordinate. We use these two
descriptions interchangeably throughout the paper. The support and weight are
\[
 \supp(c)=\{R\in\cP:c(R)\ne0\},
 \qquad \wt(c)=|\supp(c)|.
\]
For a line $\ell$, let $\chi_\ell$ be its characteristic function.
Thus $\chi_\ell(R)$ is $1$ when $R\in\ell$ and $0$ otherwise.

We first specify how a polynomial represents a function on projective
points. If $F=\alpha+H\in\Fp[X,Y,Z]$, where $\alpha\in\Fp$ and $H$ is
homogeneous of degree $p-1$ or zero, define
\begin{equation}\label{eq:polynomial-function}
 c_F(x:y:z)=F(x,y,z),\qquad (x,y,z)\ne(0,0,0).
\end{equation}
This is well defined: for every $\lambda\in\Fp^*$,
\[
 F(\lambda x,\lambda y,\lambda z)
 =\alpha+\lambda^{p-1}H(x,y,z)
 =F(x,y,z).
\]
Thus $c_F$ is the vector obtained by evaluating $F$ at all projective
points.  If $\ell$ has
equation $L=0$, then
\begin{equation}\label{eq:line-polynomial}
 \chi_\ell=c_{1-L^{p-1}}.
\end{equation}
Changing a line equation by a nonzero scalar does not change this identity. The codewords of $C(2,p)$ are exactly the functions $c_{\alpha + H}$.
This is a known result (see \cite{delsartegoethalsmacwilliams}), and we offer a short proof in Lemma~\ref{lem:code-polynomials}.

\begin{definition}[{\cite[Definition 1.16]{ASW}}]
Let $\cT$ be a family of $r$ distinct lines through a point $P$. A codeword
$u\in C(2,p)$ is called an \emph{odd codeword on $\cT$} if its support is
contained in $\bigcup_{\ell\in\cT}\ell$ and the function
$u|_{\ell\setminus\{P\}}$ is nonconstant for every $\ell\in\cT$.
We call $P$ the \emph{centre} of this pencil: it is the common point
of the concurrent lines supporting the odd codeword.
\end{definition}

Fix distinct lines $\cA=\{\ell_1,\ldots,\ell_k\}$, with nonzero linear
equations $L_1=0,\ldots,L_k=0$. Put
\begin{equation}\label{eq:arrangement-data}
 S=\bigcup_{i=1}^k\ell_i,\qquad
 D=\prod_{i=1}^kL_i,\qquad
 I(P)=\{i:P\in\ell_i\},\qquad m_P=|I(P)|.
\end{equation}
We use this notation throughout the paper. The linear factors of $D$ are called line factors.
For each $P$ with $m_P\ge3$, choose a system of homogeneous coordinates
$(U_P,V_P,W_P)$ over $\Fp$ in which $P=(0:0:1)$. These choices may be made
independently for the different points. Each $L_i$ with $i\in I(P)$ is
then a linear form in $U_P,V_P$ alone. In these coordinates, define
\begin{equation}\label{eq:pencil-product}
 D_P(U_P,V_P)=\prod_{i\in I(P)}L_i(U_P,V_P).
\end{equation}
The equations in this product are the fixed equations from
\eqref{eq:arrangement-data}, expressed in the new coordinates. Up to a nonzero scalar, $U_P^pV_P-U_PV_P^p$ is the product
of the equations of all $p+1$ lines through $P$.
Hence it is divisible by $D_P$.

\begin{theorem}\label{thm:decomposition}
Let $\cA$ be any nonempty family of $k$ distinct lines of
$\PG(2,p)$, and fix the line equations and coordinate systems
above. Every $c\in C(2,p)$ with $\supp(c)\subseteq S$ is a
linear combination of the covering line words and
odd codewords on concurrent subfamilies of $\cA$.

More precisely, such a decomposition can be chosen in the form
\begin{equation}\label{eq:decomposition}
 c=\sum_{i=1}^k a_i\chi_{\ell_i}
       +\sum_{P:m_P\ge3}c_{H_P},
\end{equation}
where $a_i\in\Fp$ and
\begin{equation}\label{eq:pencil-polynomial}
 H_P(U_P,V_P,W_P)
 =\frac{U_P^pV_P-U_PV_P^p}{D_P(U_P,V_P)}
       W_PQ_P(U_P,V_P,W_P),
\end{equation}
with each $Q_P\in\Fp[U_P,V_P,W_P]$ homogeneous of degree
$m_P-3$, or zero.
\end{theorem}

Each $H_P$ is homogeneous of degree $p-1$, or zero.
The factor $W_P$ ensures that $c_{H_P}$ vanishes on the
chosen line $W_P=0$, which does not pass through $P$.
Each nonzero $c_{H_P}$ is an odd codeword on
a subfamily of $\{\ell_i:i\in I(P)\}$ of size between
$3$ and $m_P$.

Each $H_P$ is evaluated in the coordinates chosen for $P$,
but $c_{H_P}$ is a function on the original point set $\cP$.
Thus all summands in \eqref{eq:decomposition} are functions
on the same set. The covering family need not be a minimal cover.

Theorem \ref{thm:decomposition} combined with the earlier result (Result \ref{res:sw-cover}) on small weight codewords in $C(2, p)$ has the following immediate corollary (see Subsection~\ref{sec:small weights} for a more detailed description).

\begin{theorem}
\label{thm:sw decomposition}
 Let $p > 17$ be prime and $c \in C(2,p)$ a codeword with
 \[
  0 < \wt(c) < \sqrt{\frac p2} (p+1).
 \]
 Then there exists a unique set $\mathcal A$ of
 \[
  N = \left \lceil \frac{\wt(c)}{p+1} \right \rceil
 \]
 lines in $\PG(2,p)$, such that $c$ is a linear combination of the characteristic vectors of the lines in $\mathcal A$, and odd codewords supported on subsets of concurrent lines of $\mathcal A$.
\end{theorem}

If no three covering lines are concurrent, the second sum in
\eqref{eq:decomposition} is empty, so
Theorem~\ref{thm:decomposition} yields the following.

\begin{corollary}\label{cor:dual-arc-cover}
Let $\ell_1,\ldots,\ell_k$ be distinct lines of $\PG(2,p)$,
no three of which are concurrent.
Then every $c\in C(2,p)$ with
\[
 \supp(c)\subseteq\bigcup_{i=1}^k\ell_i
\]
is a linear combination of the characteristic vectors
$\chi_{\ell_1},\ldots,\chi_{\ell_k}$. \qed
\end{corollary}

\begin{remark}\label{rem:intersection-versus-centre}
A point $P$ with $m_P\ge3$ is a possible centre, determined
by the covering family. It is an \emph{active centre} of
the decomposition
\eqref{eq:decomposition}--\eqref{eq:pencil-polynomial}
if $Q_P\ne0$, equivalently $c_{H_P}\ne0$.
Concurrency alone does not make a centre active. For example,
when $k\le p+1$, a linear combination of the covering lines
has no active centres, even if several of these lines are
concurrent.

Nor can activity be read from $c(P)$: for $m_P\le p$,
the component $c_{H_P}$ vanishes at its own centre.
For $k\le p+1$, Corollary~\ref{prop:detect-centres} shows
that the active centres are unavoidable and independent
of the chosen local coordinates.
For $k\ge p+2$, they may depend on the chosen decomposition.
\end{remark}

Section 2 gives the polynomial preliminaries, and Section 3
proves Theorem~\ref{thm:decomposition}.
Section~\ref{sec:consequences} studies the resulting
decompositions and their application to small weight codewords.

\section{Polynomial preliminaries}

The following lemma is a consequence of the polynomial description of the code due to
Delsarte, Goethals and MacWilliams \cite{delsartegoethalsmacwilliams}, recalled in
\cite[Section 4, Result 4.1]{ASW}. We give a short proof using the dimension
of $C(2,p)$. Let $\mathcal R_d$ denote the space of homogeneous polynomials of
degree $d$ in $\Fp[X,Y,Z]$, including zero, and put
$\mathcal R_d=\{0\}$ for $d<0$.

\begin{lemma}\label{lem:code-polynomials}
A function on $\cP$ belongs to $C(2,p)$ if and only if it has the
form $c_{\alpha+H}$, where $\alpha\in\Fp$ and $H$ is homogeneous
of degree $p-1$, or zero. The pair $(\alpha,H)$ is unique.
\end{lemma}

\begin{proof}
Since the characteristic function of a line with equation $L=0$
is $c_{1-L^{p-1}}$, every linear combination of line words,
and hence every word in $C(2,p)$, is of the form $c_{\alpha+H}$. It is classical that $\dim C(2,p) = \binom{p+1}2 + 1$, see \cite[Theorem 2']{GM66} or \cite[Proposition 1.4]{Sac79}. We also have $\dim\mathcal R_d=\binom{d+2}{2}$.
Thus, $\dim C(2,p)=\dim\mathcal R_{p-1}+1$.
It follows that $C(2,p)$ must contain all words of the form
$c_{\alpha+H}$.
The equality of dimensions also shows that the pair
$(\alpha,H)$ is unique.
\end{proof}

We recall the following standard
fact about homogeneous polynomials over $\Fp$.
\begin{lemma}\label{lem:vanishing-ideal}
If $F\in\mathcal R_d$ vanishes at every point of $\PG(2,p)$, then
\begin{equation}\label{eq:vanishing-ideal-representation}
 F=(X^pY-XY^p)F_{12}+(X^pZ-XZ^p)F_{13}
       +(Y^pZ-YZ^p)F_{23},
\end{equation}
where $F_{12},F_{13},F_{23}\in\mathcal R_{d-p-1}$.
In particular, such a polynomial of degree at most $p$ is zero.
\end{lemma}

The three displayed generators are homogeneous of degree
$p+1$; taking the degree-$d$ part gives the stated coefficient degrees.

Write $\bx=(X,Y,Z)^{\mathsf T}$,
$\bx^{[p]}=(X^p,Y^p,Z^p)^{\mathsf T}$ and
$\bff=(f_1,f_2,f_3)^{\mathsf T}$, where the $f_i$ are homogeneous polynomials in $X,Y,Z$.
Our use of a triple of coefficient polynomials follows
the approach described by Sziklai
\cite[Sections 11.2--11.3]{Szi}; see also
\cite{SziBook}, \cite{SziklaiSzonyi1998} and \cite{Sziklai2008}. For
$L=\lambda_0X+\lambda_1Y+\lambda_2Z$, put
$\boldsymbol{n}_L=(\lambda_0,\lambda_1,\lambda_2)^{\mathsf T}$.
For the fixed covering lines, abbreviate
$\boldsymbol{n}_i=\boldsymbol{n}_{L_i}$.
Congruences of triples are understood entrywise; thus
\begin{equation}\label{eq:normal-congruence}
 \bff\equiv h\boldsymbol{n}_L\pmod L
\end{equation}
means that the restriction of $\bff$ to $L=0$ is a polynomial
multiple of its coefficient vector, in other words $L$ divides each entry of $\bff - h \boldsymbol n_L$.

We will use changes of coordinates to simplify the equations of
covering lines and the coordinates of their intersection points.
For this purpose, we regard $\bff$ as a covector with polynomial
coefficients, transforming in the same way as the coefficients
of a line equation.

Let $\bx=M\bu$, where $\bu=(U,V,W)^{\mathsf T}$ and
$M\in\mathrm{GL}(3,p)$.
Introduce three new indeterminates $v_1,v_2,v_3$ and put
$\boldsymbol v=(v_1,v_2,v_3)^{\mathsf T}$.
Consider $\boldsymbol v^{\mathsf T}\bff(\bx)$, a linear form in $\boldsymbol v$
with coefficients in $\Fp[X,Y,Z]$; this is how we interpret $\bff$ as a
polynomial covector.
Substituting $\bx=M\bu$ and $\boldsymbol v=M\boldsymbol w$ gives
\[
 (M\boldsymbol w)^{\mathsf T}\bff(M\bu)
 =\boldsymbol w^{\mathsf T}
   \bigl(M^{\mathsf T}\bff(M\bu)\bigr).
\]
Thus the coefficient triple in the new coordinates is:
\begin{equation}\label{eq:coordinate-rule}
 \bff_{\bu}(\bu)=M^{\mathsf T}\bff(M\bu).
\end{equation}
Taking $\bff=\boldsymbol n_L$ gives the coefficient vector
$M^{\mathsf T}\boldsymbol n_L$ of $L(M\bu)$.
By \eqref{eq:coordinate-rule},
\[
 \bu^{\mathsf T}\bff_{\bu}(\bu)
 =(M\bu)^{\mathsf T}\bff(M\bu).
\]
Since $M$ has entries in $\Fp$, we also have
$(M\bu)^{[p]}=M\bu^{[p]}$, and hence
\[
 (\bu^{[p]})^{\mathsf T}\bff_{\bu}(\bu)
 =((M\bu)^{[p]})^{\mathsf T}\bff(M\bu).
\]
Thus both scalar expressions are preserved under substitution.
Moreover, $\bff$ and the line coefficients transform by the
same matrix, so \eqref{eq:normal-congruence} holds in the new
coordinates if and only if it holds in the original ones.

\begin{lemma}\label{lem:common-kernel}
Put
\begin{equation}\label{eq:frobenius-kernel-triple}
 \boldsymbol{\Omega}=
 \begin{pmatrix}Y^pZ-YZ^p\\Z^pX-ZX^p\\X^pY-XY^p\end{pmatrix}.
\end{equation}
A homogeneous triple $\bff$ of degree $d$ satisfies
$\bx^{\mathsf T}\bff=(\bx^{[p]})^{\mathsf T}\bff=0$
if and only if $\bff=K\boldsymbol{\Omega}$ for a unique
$K\in\mathcal R_{d-p-1}$.
\end{lemma}

\begin{proof}
The coefficient vectors $(X,Y,Z)$ and $(X^p,Y^p,Z^p)$ of the two
polynomial equations are linearly independent over $\Fp(X,Y,Z)$,
since $XY^p-X^pY$ is a nonzero polynomial. Their common solution
space is therefore one-dimensional and is spanned by the cross
product of these vectors, which is $\boldsymbol{\Omega}$ up to sign. Hence
$\bff=K\boldsymbol{\Omega}$ for a rational function $K$.
The entries of $\boldsymbol{\Omega}$ have greatest common divisor
$1$: the first two have greatest common divisor $Z$, up to scalar,
and the third is not divisible by $Z$. Thus the denominator of
$K$, in lowest terms, is constant.
Since $\bff$ and $\boldsymbol\Omega$ are homogeneous of
degrees $d$ and $p+1$, respectively, $K\in\mathcal R_{d-p-1}$.
The converse follows by substitution.
\end{proof}

\begin{lemma}\label{lem:reduction}
Let $H\in\mathcal R_{p-1}$ with $\supp(c_H)\subseteq S$.
There is a triple $\bff=(f_1,f_2,f_3)^{\mathsf T}$ with entries in
$\mathcal R_{k-1}$ satisfying
\begin{equation}\label{eq:two-identities}
 DH=X^pf_1+Y^pf_2+Z^pf_3,\qquad Xf_1+Yf_2+Zf_3=0.
\end{equation}
Here we used the notation of $(\ref{eq:arrangement-data})$. For every $i$, it satisfies
\begin{equation}\label{eq:normal-all-lines}
 \bff\equiv h_i\boldsymbol{n}_i\pmod {L_i},
 \qquad h_i\in\mathcal R_{k-1},
\end{equation}
and hence vanishes at every intersection of two covering lines.
Any two triples satisfying \eqref{eq:two-identities} differ by
$K\boldsymbol{\Omega}$ with $K\in\mathcal R_{k-p-2}$;
in particular, the triple $\bff$ is unique for $k\le p+1$.
\end{lemma}

\begin{proof}
The support assumption makes $DH$ vanish on $\PG(2,p)$.
Apply Lemma~\ref{lem:vanishing-ideal}, with
$F_{ij}\in\mathcal R_{k-2}$, and set
\[
 f_1=YF_{12}+ZF_{13},\qquad f_2=-XF_{12}+ZF_{23},\qquad
 f_3=-XF_{13}-YF_{23}.
\]
These satisfy \eqref{eq:two-identities}.

To describe the restriction of $\bff$ to a covering line $\ell_i$,
choose coordinates in which $L_i=X$, and write the transformed
triple again as $(f_1,f_2,f_3)^{\mathsf T}$. Put
\[
 \bar f_j(Y,Z)=f_j(0,Y,Z).
\]
Since $X$ divides $D$, restricting the two polynomial identities
to $X=0$ gives
\[
 Y\bar f_2+Z\bar f_3=0,\qquad
 Y^p\bar f_2+Z^p\bar f_3=0.
\]
This can be regarded as a system of linear equations which are independent since $YZ^p-ZY^p$ is a nonzero polynomial, so
$\bar f_2=\bar f_3=0$. Thus, on this line,
\[
 \bff(0,Y,Z)=\bar f_1(Y,Z)
 \begin{pmatrix}1\\0\\0\end{pmatrix}.
\]
The vector $(1,0,0)^{\mathsf T}$ is precisely the coefficient vector
$\boldsymbol{n}_i$ of the equation $L_i=X$. Hence
\[
 \bff\equiv h_i\boldsymbol{n}_i\pmod{L_i},
\]
with $h_i=\bar f_1$ in these coordinates. As shown in the discussion
following \eqref{eq:coordinate-rule}, the polynomial triple and the
coefficient vector of a line transform by the same matrix
$M^{\mathsf T}$. Their proportionality on the line therefore also
holds in the original coordinates.

At an intersection $P\in\ell_i\cap\ell_j$, this gives
\[
 \bff(P)=h_i(P)\boldsymbol{n}_i=h_j(P)\boldsymbol{n}_j.
\]
Since the coefficient vectors of two distinct lines are linearly
independent, $\bff(P)=0$.
Another triple $\bff'$ also satisfies (\ref{eq:two-identities}) if and only if $\bff - \bff'$ is orthogonal to $\bx$ and $\bx^{[p]}$, which is equivalent to $\bff - \bff'$ being a multiple of $\boldsymbol\Omega$ by Lemma~\ref{lem:common-kernel}.
\end{proof}

To define the \emph{multiplicity} of a homogeneous polynomial $F$
at a point $P$, we refer to \cite{FultonAlgebraicCurves} or \cite{HirschfeldKorchmarosTorres}. Choose coordinates $(U,V,W)$ in which $P=(0:0:1)$,
and write
\[
 F(u,v,1)=\sum_{i,j}a_{ij}u^iv^j,\qquad
 \operatorname{mult}_P(F)=\min\{i+j:a_{ij}\ne0\},
\]
 with $\operatorname{mult}_P(0)=\infty$. Alternatively when $F \neq 0$, $\operatorname{mult}_P(F) = \deg F - \deg_W F$. The constant term is zero precisely when
$F$ vanishes at $P$. Thus $\operatorname{mult}_P(F)\ge r$ means
that the expansion has no terms of total degree below $r$.
This definition is independent of the chosen coordinates.
For a triple, put
\[
 \operatorname{mult}_P(\bff)=\min_{1\le j\le3}
       \operatorname{mult}_P(f_j).
\]
A lower bound on its multiplicity therefore applies to each component.
The coordinate rule \eqref{eq:coordinate-rule} preserves this
multiplicity. Locally, multiplication or division by a polynomial
nonzero at $P$ does not change multiplicity.

\section{Proof of the decomposition}

A combination of the covering lines admits, after normalization, a
coefficient triple $\bff$ whose components have multiplicity at least $m_P-1$
at every intersection $P$. Our first lemma
shows that this condition also suffices. We then remove all terms of
smaller degree by subtracting odd codewords without disturbing the
required multiplicities at other intersections. The argument works for any
chosen triple from Lemma~\ref{lem:reduction}, with no restriction on $k$.

\begin{lemma}[The multiplicity criterion for line triples]\label{lem:line-triple-criterion}
Let $\bff$ be a homogeneous triple of degree $k-1$ satisfying
\eqref{eq:normal-all-lines}. It has multiplicity at least $m_P-1$
at every intersection $P$ if and only if
\begin{equation}\label{eq:remaining-line-triple}
 \bff=\sum_{i=1}^k b_i\frac{D}{L_i}\boldsymbol{n}_i
\end{equation}
for constants $b_i\in\Fp$, which are uniquely determined.
If also \eqref{eq:two-identities} holds for $H$, then
\[
 \sum_i b_i=0,\qquad H=\sum_i b_iL_i^{p-1},
 \qquad c_H=-\sum_i b_i\chi_{\ell_i}.
\]
\end{lemma}

\begin{proof}
Put $\boldsymbol{T}_i=(D/L_i)\boldsymbol{n}_i$.
Each $D/L_i$ contains at least $m_P-1$ line factors through $P$,
so every combination of the $\boldsymbol{T}_i$ has the stated multiplicities.
Now assume that $\bff|_{\ell_i}=h_i\boldsymbol{n}_i$ for every $i$
and that $\bff$ has multiplicity at least $m_P-1$ at every intersection $P$.
Since $\boldsymbol{n}_i$ is a nonzero constant vector, $h_i$ is a constant multiple of the restriction of some $f_j$ to $\ell_i$. Thus it has
multiplicity at least $m_P-1$ at every intersection $P$ on $\ell_i$.

The polynomial $(D/L_i)|_{\ell_i}$ has exactly these zeros and
multiplicities, and
\[
 \sum_{P\in\ell_i,\,m_P\ge2}(m_P-1)=k-1.
\]
As $h_i$ is homogeneous of degree $k-1$, it follows that
\begin{equation}\label{eq:constant-normal-coefficient}
 \bff\equiv b_i\frac{D}{L_i}\boldsymbol{n}_i\pmod{L_i}.
\end{equation}
Here $b_i\in\Fp$ is constant; this includes $h_i=0$ and $k=1$.

By \eqref{eq:constant-normal-coefficient}, $L_i$ divides every entry of $\bff-b_i\boldsymbol T_i$.
Since $L_i$ also divides
every entry of $\boldsymbol T_j$ for $j\ne i$, it divides every entry
of $\boldsymbol f-\sum_j b_j\boldsymbol T_j$. This holds for every $i$,
so each entry is divisible by $D$.
Its degree is less than $k$, so it is zero and hence $\bff$ is of the desired form.  Restriction to $\ell_i$
determines $b_i$ uniquely.

Now assume in addition that \eqref{eq:two-identities} holds for $H$. Since $\boldsymbol{n}_i$ is the coefficient vector of $L_i$, with
entries in $\mathbb F_p$,
\[
 \boldsymbol{x}^{\mathsf T}\boldsymbol{n}_i=L_i,
 \qquad
 (\boldsymbol{x}^{[p]})^{\mathsf T}\boldsymbol{n}_i=L_i^p.
\]
Thus, substituting
$\boldsymbol{f}=\sum_i b_i(D/L_i)\boldsymbol{n}_i$
into \eqref{eq:two-identities}, we obtain
\[
 0=\sum_i b_i\frac{D}{L_i}L_i=D\sum_i b_i,
 \qquad
 DH=\sum_i b_i\frac{D}{L_i}L_i^p
   =D\sum_i b_iL_i^{p-1}.
\]
Cancelling $D$ yields $\sum_i b_i=0$ and $H=\sum_i b_iL_i^{p-1}$.
Since $L_i^{p-1}$ represents $\boldsymbol{1}-\chi_{\ell_i}$ by
\eqref{eq:line-polynomial}, we obtain $c_H=-\sum_i b_i\chi_{\ell_i}$.
\end{proof}

To obtain the multiplicities required by
Lemma~\ref{lem:line-triple-criterion}, we use the pencil construction
of \cite[Theorem 4.2]{ASW}, written in our coordinates as
\eqref{eq:pencil-polynomial}. Fix $P$ with $m=m_P\ge3$ and abbreviate
its chosen coordinates to $(U,V,W)$. For any homogeneous polynomial
$Q_P$ of degree $m-3$, possibly zero, this construction gives a
codeword $c_{H_P}$ supported on the covering lines through $P$.

Put $B_P(U,V)=(U^pV-UV^p)/D_P(U,V)$. For each covering line $\ell_i$ through $P$,
choose $(u_i,v_i)\ne(0,0)$ with $L_i(u_i,v_i)=0$. The points of
$\ell_i$ other than $P$ are $(u_i:v_i:t)$, $t\in\Fp$, and
substitution gives
\begin{equation}\label{eq:line-restriction}
 c_{H_P}(u_i:v_i:t)=B_P(u_i,v_i)\,tQ_P(u_i,v_i,t),
 \qquad \deg_t\bigl(tQ_P(u_i,v_i,t)\bigr)\le m-2<p.
\end{equation}
If $L_i\nmid Q_P$, then $g_i(T)=TQ_P(u_i,v_i,T)$ is a nonzero
polynomial of degree less than $p$. Since $g_i(0)=0$, if $g_i$ were constant
on $\Fp$, it would vanish at all $p$ elements of $\Fp$,
which is impossible. As $B_P(u_i,v_i)\ne0$, the restriction of
$c_{H_P}$ to $\ell_i\setminus\{P\}$ is therefore nonconstant.
If $L_i\mid Q_P$, this restriction is zero.
For $Q_P\ne0$, denote by $\mathcal T_P$ the lines on which $c_{H_P}$
is nonconstant outside $P$. Thus, these are
\begin{equation}\label{eq:active-pencil}
 \mathcal T_P=\{\ell_i:P\in \ell_i,\ L_i\nmid Q_P\},
 \qquad 3\le|\mathcal T_P|\le m.
\end{equation}
The word $c_{H_P}$ is an odd codeword on $\mathcal T_P$;
the lower bound follows from \cite[Corollary 4.4]{ASW} with $q=p$. Here $Q_P$ is a free parameter; the next lemma determines it from
the given coefficient triple to obtain the required multiplicity at $P$.

\begin{lemma}[Removing the lower-degree terms at one point]\label{lem:local-pencil-subtraction}
Let $H\in\mathcal R_{p-1}$ and let $\bff$ be a homogeneous triple
of degree $k-1$ satisfying \eqref{eq:two-identities}.
Fix $P$ with $m=m_P\ge3$, use its chosen coordinates $(U,V,W)$,
and write $D=D_PE$, where $E(P)\ne0$.
There is a unique homogeneous polynomial $Q_P$ of degree $m-3$,
possibly zero, for which the triple
\begin{equation}\label{eq:correction-triple}
 f_{P,1}=EVWQ_P,\qquad f_{P,2}=-EUWQ_P,\qquad f_{P,3}=0
\end{equation}
has the following property: $\bff-\bff_P$ has multiplicity at least $m-1$ at $P$. Moreover, $\bff_P$ has multiplicity at least
$m_R-1$ at every other intersection $R$.

The triple $\bff_P$ satisfies \eqref{eq:normal-all-lines} and
\begin{equation}\label{eq:correction-identities}
 Uf_{P,1}+Vf_{P,2}+Wf_{P,3}=0,\qquad
 U^pf_{P,1}+V^pf_{P,2}+W^pf_{P,3}=DH_P,
\end{equation}
where $H_P$ is given by \eqref{eq:pencil-polynomial} with this $Q_P$.
Furthermore, $Q_P=0$ if and only if
$\operatorname{mult}_P(\bff)\ge m-1$.
\end{lemma}

\begin{proof}
By the restriction argument in Lemma~\ref{lem:reduction},
every triple satisfying \eqref{eq:two-identities} also satisfies
\eqref{eq:normal-all-lines}.
Choose coordinates $(U,V,W)$ so that $P=(0:0:1)$, and transform
$\bff$ by \eqref{eq:coordinate-rule}. Put $W=1$; in the following
local calculations, write $f_j$ and $E$ for $f_j(U,V,1)$ and $E(U,V,1)$.
Choose polynomials $a,b$ of degree at most $m-2$ such that
\begin{equation}\label{eq:local-coefficient-comparison}
 r_1=f_1-Ea,\qquad r_2=f_2-Eb
\end{equation}
have no terms of degree below $m-1$. Comparing coefficients
successively in degrees $0,\ldots,m-2$ determines $a,b$ uniquely,
since $E(0,0)\ne0$.

On a covering line $\alpha U+\beta V=0$ through $P$,
\eqref{eq:normal-all-lines} gives
\[
 (f_1,f_2,f_3)^{\mathsf T}
   =h(\alpha,\beta,0)^{\mathsf T},
\]
where $(\alpha,\beta,0)^{\mathsf T}$ is its coefficient vector.
Hence $Uf_1+Vf_2=h(\alpha U+\beta V)=0$ on this line, and therefore
\[
 E(Ua+Vb)=-Ur_1-Vr_2.
\]
The right-hand side has no terms of degree below $m$, because
multiplication by $U$ or $V$ increases each term's degree by one.
Since $E(0,0)\ne0$, the same holds for $Ua+Vb$ restricted to the line.
But
\[
 \deg(Ua+Vb)\le 1+\max\{\deg a,\deg b\}\le m-1,
\]
so this restriction is zero. Thus all $m$ line factors of $D_P$
divide $Ua+Vb$, forcing $Ua+Vb=0$. Coprimality of $U,V$ gives
\begin{equation}\label{eq:local-shape}
 a=Vg_P,\qquad b=-Ug_P,\qquad \deg g_P\le m-3.
\end{equation}
Returning to homogeneous coordinates, set
\begin{equation}\label{eq:assembled-Q}
 Q_P(U,V,W)=W^{m-3}g_P(U/W,V/W).
\end{equation}
The degree bound makes this a homogeneous polynomial. Define
\[
 \bff_P=EWQ_P(V,-U,0)^{\mathsf T}.
\]
When $W=1$, we have $Q_P(U,V,1)=g_P(U,V)$, so its first two
components are $EVg_P=Ea$ and $-EUg_P=Eb$, by
\eqref{eq:local-shape}. Thus $f_1-f_{P,1}=r_1$ and
$f_2-f_{P,2}=r_2$ have multiplicity at least $m-1$ at $P$. By the definition of $\bff_P$,
\[
 Uf_{P,1}+Vf_{P,2}+Wf_{P,3}
 =EWQ_P(UV-VU)=0.
\]
Subtracting this identity from $Uf_1+Vf_2+Wf_3=0$
and setting $W=1$ gives \[
 f_3-f_{P,3}=-Ur_1-Vr_2,
\]
which has multiplicity at least $m$ at $P$.
Uniqueness of $a,b$ gives
uniqueness of $Q_P$; moreover, $Q_P=0$ if and only if
$\operatorname{mult}_P(\bff)\ge m-1$.

Direct substitution gives
\[
 U^pf_{P,1}+V^pf_{P,2}+W^pf_{P,3}
   =E(U^pV-UV^p)WQ_P=DH_P,
\]
completing \eqref{eq:correction-identities}.
On a covering line $\alpha U+\beta V=0$ through $P$, write
$U=\beta t$, $V=-\alpha t$. Then
\[
 (V,-U,0)^{\mathsf T}=-t(\alpha,\beta,0)^{\mathsf T},
\]
so $\bff_P$ is a polynomial multiple of its coefficient vector.
On every other covering line (not through $P$), $E$ vanishes. Hence
\eqref{eq:normal-all-lines} also holds.

Finally, at most one covering line joins $P$ to another intersection
$R$. Hence $E$ contains at least $m_R-1$ line factors through $R$,
giving every component of $\bff_P$ the required multiplicity there.
Returning to the original coordinates by the inverse of
\eqref{eq:coordinate-rule} preserves these multiplicities.
\end{proof}

\begin{proof}[Proof of Theorem~\ref{thm:decomposition}]
Write $c=c_{\alpha+H_0}$ and normalize by one covering line:
\begin{equation}\label{eq:normalization}
 c^{(0)}=c-\alpha\chi_{\ell_1}=c_H,
 \qquad H=H_0+\alpha L_1^{p-1}.
\end{equation}
Its support remains in $S$. Choose $\bff$ as in
Lemma~\ref{lem:reduction}, and apply
Lemma~\ref{lem:local-pencil-subtraction} at every $P$ with $m_P\ge3$,
always using this original triple. Express all terms in the original
coordinates and subtract:
\begin{equation}\label{eq:corrected-triple}
 f'_j=f_j-\sum_{P:m_P\ge3}f_{P,j}\quad(j=1,2,3),\qquad
 H'=H-\sum_{P:m_P\ge3}H_P.
\end{equation}
Each subtraction removes the lower-degree terms at its own point
and preserves the required multiplicities elsewhere. At double points,
every component already has multiplicity at least one by
Lemma~\ref{lem:reduction}. Hence, at every intersection $R$,
\begin{equation}\label{eq:vanishing-orders}
 \operatorname{mult}_R(f'_j)\ge m_R-1\qquad(j=1,2,3).
\end{equation}
The remaining triple still satisfies \eqref{eq:normal-all-lines} and
\begin{equation}\label{eq:remaining-identities}
 DH'=X^pf'_1+Y^pf'_2+Z^pf'_3,\qquad
 Xf'_1+Yf'_2+Zf'_3=0.
\end{equation}
Lemma~\ref{lem:line-triple-criterion} gives
$c_{H'}=-\sum_i b_i\chi_{\ell_i}$ with $\sum_i b_i=0$.
Restoring \eqref{eq:normalization} yields
\[
 c=\alpha\chi_{\ell_1}-\sum_i b_i\chi_{\ell_i}
      +\sum_{P:m_P\ge3}c_{H_P}.
\]
Thus $a_1=\alpha-b_1$ and $a_i=-b_i$ for $i>1$ give the required
decomposition. By \eqref{eq:active-pencil}, each nonzero pencil
summand is an odd codeword on its active family, completing the proof.
\end{proof}

\section{Consequences of the decomposition}\label{sec:consequences}

\subsection{Uniqueness and unavoidable components}\label{sec:forced-components}

Fix the codeword $c$ and the covering family $\cA$ as in
Theorem~\ref{thm:decomposition}. Throughout this subsection, all defining
lines of the components must belong to $\cA$. A component is a nonzero
scalar multiple of a line word or an odd codeword; repeated
line terms are combined. Write one decomposition of the prescribed form as
\[
 c=\sum_i a_i\chi_{\ell_i}+\sum_{P\in\mathcal M}c_{H_P},
 \qquad \mathcal M=\{P:m_P\ge3\}.
\]
Put $\cA_P=\{\ell_i:P\in\ell_i\}$ and
$\mathcal B=\{P:c_{H_P}\ne0\}$. For $P\in\mathcal B$, let
$\cT_P$ be the active family of $c_{H_P}$ in \eqref{eq:active-pencil}.

For $k\le p+1$, Lemma~\ref{lem:reduction}, with the fixed line
correction used in Section~3 (i.e. removing the constant term
from the polynomial representation), determines the coefficient
triple uniquely. Lemma~\ref{lem:local-pencil-subtraction} then
determines each $Q_P$, and Lemma~\ref{lem:line-triple-criterion}
determines the remaining line coefficients. Thus the decomposition
\eqref{eq:decomposition}--\eqref{eq:pencil-polynomial} is unique;
recall that it has at most one odd component $c_{H_P}$ at each
centre $P$, and this component vanishes on the chosen line $W_P=0$.

We now allow odd components that need not vanish on $W_P=0$,
and several odd components with the same centre.
Fix a centre $P$ occurring in such an expression and add all
the odd components centred there. Their sum is a codeword
supported on the lines of $\cA_P$. Apply
Theorem~\ref{thm:decomposition} to this sum, using $\cA_P$
as the covering family and the chosen coordinates at $P$.
All these lines meet at $P$, and every other point lies on
at most one of them. Thus the only possible odd term supplied
by the theorem is centred at $P$ and has the form
\eqref{eq:pencil-polynomial}. Replace the sum by this term
and the resulting line terms, transferring the latter to
the line part of the expression. The odd components at
other centres remain unchanged.

Suppose now that an expression contains no odd component
centred at $P$. Applying this procedure at all its centres
gives a decomposition
\eqref{eq:decomposition}--\eqref{eq:pencil-polynomial}
whose term at $P$ is still zero: no new centre has been
introduced. Uniqueness therefore implies $c_{H_P}=0$.
Consequently, whenever $c_{H_P}\ne0$, every expression must
contain an odd component centred at $P$.

If there is exactly one odd component at $P$, subtracting
the resulting line terms changes its restriction to each line
through $P$ only by a constant outside $P$. Hence the new
odd term is nonzero and has the same defining family;
the line correction uses only lines of that family.
Applying this argument to each $c_{H_P}$ with another choice
of local coordinates, and then using uniqueness, shows that
$\mathcal B$ and the families $\cT_P$ are independent of these
choices.

\begin{corollary}[Uniqueness and unavoidable centres]
\label{prop:detect-centres}
Assume $k\le p+1$. All defining lines in the expressions below
are required to belong to $\cA$.
\begin{enumerate}
\item
For fixed local coordinates, the decomposition
\eqref{eq:decomposition}--\eqref{eq:pencil-polynomial}
is unique. In this decomposition, each $c_{H_P}$ vanishes
on its own chosen line $W_P=0$.

\item
If $c_{H_P}\ne0$, then every expression for $c$ as a sum
of line components and odd codewords contains
at least one odd component with centre $P$.

If there is exactly one such component, its defining family
is $\cT_P$, and it differs from $c_{H_P}$ by a linear
combination of the line words from $\cT_P$.
\end{enumerate}
The set $\mathcal B$ and the active families $\cT_P$
are independent of the chosen local coordinates.
\end{corollary}

In this range, a centre outside $\mathcal B$ can occur only
with at least two odd components, since a single odd component
would give a nonzero term in the prescribed decomposition.

The minimum number of odd components is therefore $s=|\mathcal B|$.
We now require exactly one odd component at each unavoidable centre
and no odd components elsewhere. Under this restriction, we determine
the minimum number of separate line components. Put
\begin{equation}\label{eq:residual-lines}
 \mathcal U=\bigcup_{P\in\mathcal B}\cT_P,
 \qquad \mathcal E=\{\ell_i:a_i\ne0\}\setminus\mathcal U,
 \qquad e=|\mathcal E|.
\end{equation}

In the following proposition, the odd components are not required
to vanish on the chosen lines $W_P=0$.

\begin{proposition}[Unavoidable line components]\label{prop:unavoidable-lines}
Assume $k\le p+1$. Every expression for $c$ with exactly $s$ odd
components contains the separate line terms $a_i\chi_{\ell_i}$ for
$\ell_i\in\mathcal E$. Exactly $e$ line components suffice.
The set $\mathcal E$ and these coefficients are independent of the
chosen local coordinates.
\end{proposition}

\begin{proof}
There is one odd component at each $P\in\mathcal B$, and
Corollary~\ref{prop:detect-centres} shows that it differs from $c_{H_P}$
only by line terms from $\cT_P$. Thus the coefficients outside
$\mathcal U$ cannot change. Conversely, assign each nonzero line term
on $\mathcal U$ to an active family containing its line. Adding the assigned terms to $c_{H_P}$  leaves it nonconstant on each line of
$\cT_P$ outside $P$, and hence gives an odd codeword
on $\cT_P$. This word need not vanish on $W_P=0$.
This leaves precisely the $e$ line terms in $\mathcal E$.
A change of local coordinates also changes each $c_{H_P}$
only by line terms from $\cT_P$, proving the last assertion.
\end{proof}

More precisely, all expressions attaining both minima have the form
\[
 c=\sum_{P\in\mathcal B}v_P
      +\sum_{\ell_i\in\mathcal E}a_i\chi_{\ell_i},
 \qquad
 v_P=c_{H_P}+\sum_{\ell_i\in\cT_P}b_{P,i}\chi_{\ell_i},
\]
where
\begin{equation}\label{eq:shared-line-freedom}
 \sum_{P:\,\ell_i\in\cT_P}b_{P,i}=a_i
 \qquad(\ell_i\in\mathcal U).
\end{equation}
These are exactly the conditions obtained by comparing the line
coefficients in the prescribed form. Thus the expression with $s$ odd
and $e$ line components is unique, up to their order, if and only if
no line belongs to two active families. On a shared line, its coefficient
can be distributed between the corresponding odd components.

\subsection{The minimum number of components}\label{sec:components}

In this subsection, assume $p>2$ and $k\le p+1$, and retain the notation of
Subsection~\ref{sec:forced-components}.
Proposition~\ref{prop:unavoidable-lines} minimizes the number of line
components among expressions with exactly $s$ odd components.
We now allow any number of odd components and minimize the total
number of odd components and line components.

For example, take $\cA=\{\ell_1,\ell_2,\ell_3\}$, where the three
lines pass through $P$, and put
\[
 c=\chi_{\ell_1}+\chi_{\ell_2}+\chi_{\ell_3}.
\]
Then $s=0$ and $e=3$. If $u$ is any odd codeword on
these lines, then $c-u$ is also such a word: on each
$\ell_i\setminus\{P\}$, its restriction is $1-u$, which is
nonconstant. Thus $c=u+(c-u)$ replaces three line components
by two odd components.

Let $\mu_{\cA}(c)$ denote the minimum total number of components,
always using defining lines from $\cA$. Let $\mu_{\cA}(0)=0$, when $c$ is the $0$ codeword.
For the next lemma, we recall the following existence result.

\begin{result}[{\cite[Corollary 4.9]{ASW}}]
\label{res:odd-word-existence}
Let $p$ be prime and let $\ell_1,\ldots,\ell_m$ be distinct lines
of $\PG(2,p)$ through a point $P$, where $3\le m\le p+1$.
There exists an odd codeword $u$ on these $m$ lines
such that $u$ is not a linear combination of codewords each
supported on fewer than $m$ lines through $P$.
\end{result}

\begin{lemma}\label{lem:two-odd-words}
For $p>2$ and $3\le m\le p+1$, every codeword supported on $m$
concurrent lines is a sum of two odd codewords,
each on all $m$ lines.
\end{lemma}

\begin{proof}
Let $\ell_1,\ldots,\ell_m$ be the given lines, with common point $P$,
and let $c$ be the given codeword. Choose an odd codeword
$u$ on these lines as in Result~\ref{res:odd-word-existence}.

Suppose that $c-\lambda u$ is constant on some
$\ell_i\setminus\{P\}$. Subtracting the corresponding multiple
of $\chi_{\ell_i}$ leaves a codeword supported on the other
$m-1$ lines. Thus $c-\lambda u$ is a sum of codewords each
supported on fewer than $m$ lines through $P$.

This can happen for at most one $\lambda\in\Fp$: two distinct
values $\lambda,\mu$ would express
\[
 (\mu-\lambda)u=(c-\lambda u)-(c-\mu u)
\]
as such a sum, contrary to the choice of $u$.
Since $p>2$, we can choose a nonzero $\lambda$ for which
$c-\lambda u$ is nonconstant on every $\ell_i\setminus\{P\}$.
Then $c=\lambda u+(c-\lambda u)$ is the required decomposition.
\end{proof}

Recall that $\mathcal M=\{P:m_P\ge3\}$ and
$\cA_P=\{\ell_i:P\in\ell_i\}$. The set $\mathcal B$ consists
of the unavoidable odd centres, with $s=|\mathcal B|$;
$\mathcal E$ consists of the lines that must occur separately
when exactly $s$ odd components are used, with $e=|\mathcal E|$.

In the formula below, $\mathcal J$ records the centres at which
two odd components are used.

\begin{theorem}\label{thm:minimum-components} Assume $p>2$ and $k\le p+1$.
The minimum total number of components is
\begin{equation}\label{eq:minimum-components}
 \mu_{\cA}(c)=\min_{\mathcal J\subseteq\mathcal M}
 \left\{|\mathcal B\setminus\mathcal J|+2|\mathcal J|
       +\left|\mathcal E\setminus
                    \bigcup_{P\in\mathcal J}\cA_P\right|\right\}.
\end{equation}
In particular, $s\le\mu_{\cA}(c)\le s+e$, with
$\mu_{\cA}(c)=s$ if and only if $\mathcal E$ is empty.
\end{theorem}

\begin{proof}
By Corollary~\ref{prop:detect-centres} and
Lemma~\ref{lem:two-odd-words}, a minimum expression has one or two
odd components at each centre in $\mathcal B$, and zero or two
elsewhere. To identify the line terms already present in the original
expression, temporarily replace each pair by its decomposition
on $\cA_P$ from Theorem~\ref{thm:decomposition}.
The resulting expression has exactly $s$ odd components,
although it may have more line components.
By Proposition~\ref{prop:unavoidable-lines}, it contains all
the separate line terms on $\mathcal E$.
Since the replacements introduce line terms only through centres
in $\mathcal J$, the terms on lines of $\mathcal E$ avoiding
$\mathcal J$ were already present in the original expression.
This gives the lower bound.

To show that this count can be attained, fix any
$\mathcal J\subseteq\mathcal M$ and start with the expression
from Proposition~\ref{prop:unavoidable-lines}.
Assign each line term from $\mathcal E$ whose line meets
$\mathcal J$ to one such point.
At each $P\in\mathcal J$, Lemma~\ref{lem:two-odd-words} replaces
the assigned line terms and the existing odd component, if any,
by two odd components.
This gives exactly the number of components inside the minimum.
Taking the minimum over $\mathcal J$ proves equality.
\end{proof}

\subsection{The number of decompositions and dimension}\label{sec:dimension}

We now allow arbitrary $k$.

\begin{corollary}\label{cor:dimension}
Fix the covering lines and the local coordinates as in
Theorem~\ref{thm:decomposition}, and put
\begin{equation}\label{eq:relation-dimension}
 \nu(k)=
 \begin{cases}
 0,&k\le p+1,\\
 \binom{k-p}{2},&k\ge p+2.
 \end{cases}
\end{equation}
Then the following hold.
\begin{enumerate}
\item
For each $c\in C(2,p)$ with $\supp(c)\subseteq S$, there are
exactly $p^{\nu(k)}$ choices of the coefficients $a_i$ and
polynomials $Q_P$ giving $c$ in
\eqref{eq:decomposition}--\eqref{eq:pencil-polynomial}.
In particular, this decomposition is unique if and only if
$k\le p+1$.

\item
The codewords of $C(2,p)$ whose supports are contained in $S$
form an $\Fp$-vector space $\mathcal C(S)$ of dimension
\begin{equation}\label{eq:dimension}
 \dim_{\Fp}\mathcal C(S)
 =k+\sum_{P:m_P\ge3}\binom{m_P-1}{2}-\nu(k).
\end{equation}
\end{enumerate}
\end{corollary}

\begin{proof}
First fix a codeword $c$. By the construction in Section~3 and
Lemmas~\ref{lem:local-pencil-subtraction} and
\ref{lem:line-triple-criterion}, its coefficient triples
correspond bijectively to its decompositions in the prescribed
form, using the fixed initial line correction from Section~3.

Choose one such triple $\bff_0$. By Lemma~\ref{lem:reduction},
the set of all coefficient triples for $c$ is
\begin{equation}\label{eq:decomposition-triple-family}
 \bff_0+
 \{K\boldsymbol\Omega:K\in\mathcal R_{k-p-2}\}.
\end{equation}
The map $K\mapsto K\boldsymbol\Omega$ is injective, so the vector space of triples $K\boldsymbol\Omega$ has dimension
$\dim\mathcal R_{k-p-2}=\nu(k)$.
Translating this vector space by $\bff_0$ preserves its
$p^{\nu(k)}$ elements, which correspond bijectively to the
parameter choices giving $c$.

We now allow all parameters $a_i,Q_P$ to vary freely,
so the resulting codeword may also vary.
Each of $a_1,\ldots,a_k$ can be chosen independently
from $\Fp$, giving $k$ independent coefficients.
For each $P$ with $m_P\ge3$, the homogeneous polynomial
$Q_P$ has degree $m_P-3$ in three variables, and hence
has $\binom{m_P-1}{2}$ independently chosen coefficients.
Thus the full parameter space has dimension
$k+\sum_{P:m_P\ge3}\binom{m_P-1}{2}$.

Sending these parameters to the codeword
$\sum_i a_i\chi_{\ell_i}+\sum_P c_{H_P}$ gives a linear
map onto $\mathcal C(S)$ by Theorem~\ref{thm:decomposition}.
Its kernel consists of the parameter choices that give
the zero codeword. By the first part of the proof, there
are $p^{\nu(k)}$ such choices, so the kernel has dimension
$\nu(k)$. Subtracting this dimension from that of the full
parameter space gives \eqref{eq:dimension}.
\end{proof}

For $k>p+1$, even the active centres can depend on the representation.
Take all $p+1$ lines through $P=(0:0:1)$ and the line $W=0$, with
$D_P=U^pV-UV^p$. Then
\[
 \boldsymbol 1=\sum_{\ell\ni P}\chi_\ell
               =\chi_{W=0}+c_{W^{p-1}}.
\]
The second expression contains the odd codeword
$c_{W^{p-1}}$, centred at $P$, with $Q_P=W^{p-2}$.
All $p+1$ lines through $P$ are active: on each of them,
this word is zero at its intersection with $W=0$ and one elsewhere.
The first expression has no odd component.
Both are representations for the same prescribed family of $p+2$ lines.

\subsection{Small weight codewords}\label{sec:small weights}

For codewords of small weight, the theorem of Sz\H onyi and Weiner
provides a cover of the support by few lines. We can then apply
Theorem~\ref{thm:decomposition} to these lines.

\begin{result}[{\cite[Theorem 4.2 and Remark 3.3]{SW}}]
\label{res:sw-cover}
Let $p>17$ be prime and let $0\ne c\in C(2,p)$ satisfy
\[
 \wt(c)<\sqrt{p/2}\,(p+1).
\]
Put $N=\lceil\wt(c)/(p+1)\rceil$.
Then $\supp(c)$ is covered by a unique family $\cA$ of $N$ lines.
Every line of $\cA$ contains at least $p+1-N$ points of
$\supp(c)$, and every other line contains at most $N$.
\end{result}

Uniqueness follows since a cover by at most $N$ lines
omitting a line of $\cA$ covers at most $N$ of its support
points, whereas $p+1-N>N$.

\begin{corollary}\label{cor:weight-range}\label{prop:unique-small-cover}
With $c$, $N$ and $\cA$ as in Result~\ref{res:sw-cover}, there is
an expression
\[
 c=\sum_{i=1}^t a_i\chi_{\ell_i}+\sum_{j=1}^s u_j,
 \qquad
 \left|\{\ell_1,\ldots,\ell_t\}
        \cup\bigcup_{j=1}^s\mathcal T_j\right|\le N,
\]
where $a_i\in\Fp^*$, $\ell_i\in\cA$, and each $u_j$ is an odd codeword on a family $\mathcal T_j\subseteq\cA$.
Either sum may be empty.
For fixed local coordinates, the decomposition
\eqref{eq:decomposition}--\eqref{eq:pencil-polynomial} on $\cA$ is unique.
\end{corollary}

\begin{proof}
Apply Theorem~\ref{thm:decomposition} to the covering family $\cA$
and omit zero summands. Since $N\le p+1$, uniqueness follows
from Corollary~\ref{prop:detect-centres}.
\end{proof}

A less formal description of the corollary above is Theorem \ref{thm:sw decomposition}.

\section*{Acknowledgements}
Sam Adriaensen was supported by grant 12A3Y25N of Research Foundation Flanders (FWO).
Project no.\ 153080 has been implemented with the support provided by the
Ministry of Culture and Innovation of Hungary from the National Research,
Development and Innovation Fund, financed under the ADVANCED\_25 funding scheme.

The second author was partially supported by the Slovenian Research Agency,
research project N1-0429 and by Dynasnet European Research Council Synergy project ERC-2018-SYG 810115.

\section*{Declaration on the use of AI}

The authors used GPT-6 Astra through ChatGPT for interactive
discussions to develop mathematical arguments.
The authors take full responsibility for the content of this
manuscript.

\bibliographystyle{alpha}
\bibliography{ref}

\end{document}